\documentclass[11pt]{amsart}

\usepackage{amssymb}
\usepackage[letterpaper,textwidth=430pt,textheight=674pt,centering,headsep=15pt]{geometry}
\usepackage{microtype}
\usepackage[hidelinks]{hyperref}
\hypersetup{pdftitle={A geometric resolution of the critical Lin\textendash Ni conjecture on three-dimensional Riemannian manifolds},
            pdfauthor={Haidong Yang and Xu Zhang}}

\newtheorem{theorem}{Theorem}[section]
\newtheorem{lemma}[theorem]{Lemma}
\theoremstyle{remark}
\newtheorem*{remark}{Remark}
\theoremstyle{plain}
\newcommand{\R}{\mathbb R}
\newcommand{\II}{\mathrm{II}}
\newcommand{\Ric}{\operatorname{Ric}}
\newcommand{\Vol}{\operatorname{Vol}}
\newcommand{\tr}{\operatorname{tr}}
\newcommand{\dv}{\,dv_g}
\newcommand{\ds}{\,d\sigma_g}
\newcommand{\divg}{\operatorname{div}}
\newcommand{\HS}{\nabla^2}

\newcommand{\norm}[1]{\lVert #1\rVert}
\numberwithin{equation}{section}
\begin{document}

\title[The critical Lin--Ni conjecture in dimension three]
      {\small A geometric resolution of the critical Lin--Ni conjecture\\
       on three-dimensional Riemannian manifolds}

\author{Haidong Yang}
\address[Haidong Yang]{School of Mathematics and Statistics, HNP-LAMA, Central South University,
Changsha 410083, P. R. China}
\email{hdyang@csu.edu.cn, \detokenize{hdyang_math@163.com}}

\author{Xu Zhang}
\address[Xu Zhang]{School of Mathematics and Statistics, HNP-LAMA, Central South University,
Changsha 410083, P. R. China}
\email{zhangxu0725@csu.edu.cn, darkblue1121@163.com}

\date{}

\begin{abstract}
In 1986, Lin and Ni~\cite{LN} conjectured that every positive solution of
\[
 -\Delta u+\mu u=u^{(n+2)/(n-2)}\quad\text{in }\Omega,\qquad
 \partial_\nu u=0\quad\text{on }\partial\Omega
\]
is constant for all sufficiently small $\mu>0$, where
$\Omega\subset\R^n$ is a smooth bounded connected domain and $n\ge3$.
We give a complete answer to this problem in dimension three.
More generally, on a compact connected three-dimensional Riemannian
manifold with smooth nonempty boundary, a nonconstant positive solution
exists for every sufficiently small $\mu>0$ if and only if the boundary
mean curvature with respect to the outward unit normal is negative
somewhere. In this case
we construct solutions concentrating near the set of minima of the
mean curvature and determine their concentration scale.
\end{abstract}

\maketitle

\section{Introduction}\label{sec:intro}

The Lin--Ni conjecture arose from the study of chemotaxis. For a
logarithmic sensitivity function, the stationary Keller--Segel system
reduces, after normalization, to the Neumann problem
\[
 -d\Delta v+v=v^p\quad\text{in }\Omega,\qquad
 \partial_\nu v=0\quad\text{on }\partial\Omega,
\]
where $\Omega\subset\R^n$ is a smooth bounded connected domain,
$n\ge3$, $\nu$ is the outward unit normal, $d>0$ and $p>1$.
We refer to Lin, Ni and Takagi~\cite{LNT} for the derivation.
The solution $v\equiv1$ represents a spatially homogeneous steady
state. Can a nonconstant positive steady state persist when the
diffusion coefficient $d$ is large?

In 1986, Lin and Ni~\cite{LN} conjectured that for each fixed $p>1$,
nonconstant positive solutions exist for small $d$, whereas every
positive solution is constant for large $d$. Setting $\mu=d^{-1}$
and $u=\mu^{1/(p-1)}v$, we obtain
\[
 -\Delta u+\mu u=u^p\quad\text{in }\Omega,\qquad
 \partial_\nu u=0\quad\text{on }\partial\Omega.
\]
Thus for all sufficiently small $\mu>0$, the conjecture predicts
that $u\equiv\mu^{1/(p-1)}$ is the only positive solution. Lin,
Ni and Takagi~\cite{LNT} proved this for $1<p<(n+2)/(n-2)$.
For quantitative estimates on convex domains, see also Dolbeault
and Kowalczyk~\cite{DK}.

\smallskip
At the critical exponent $p=(n+2)/(n-2)$, the answer depends on
both the dimension and the geometry of the domain. Adimurthi and Yadava~\cite{AY91} proved radial
uniqueness on balls in dimension three and found nonconstant radial
solutions in dimensions four, five and six.
For related asymptotic results on radial solutions, see Budd, Knaap
and Peletier~\cite{BKP}.
Adimurthi and Yadava~\cite{AY93} subsequently proved that on general
domains every least-energy solution is constant for small $\mu$.
Adimurthi and Yadava~\cite{AY97} also proved radial uniqueness on
balls for $n\ge7$.

Rey and Wei~\cite{RW} used
finite-dimensional reduction to construct solutions with $k$ interior
peaks on any smooth bounded domain in $\R^5$ for each
$k\ge1$ and all $0<\mu<\mu_0(\Omega,k)$. Wang, Wei and Yan~\cite{WWYneg} constructed sequences of
positive solutions with energies tending to infinity for each fixed
$\mu>0$ on certain symmetric nonconvex domains in $\R^n$, $n\ge3$.
Wang, Wei and Yan~\cite{WWYconv} later proved the same result for
a class of symmetric convex domains, including balls, when $n\ge4$.
Thus, in dimensions $n\ge7$, even a ball admits infinitely many
positive solutions for small $\mu$, only one of which is radial.
In both papers, the authors constructed counterexamples to
the critical Lin--Ni conjecture by finite-dimensional reduction.
They started with a superposition of $k$ Talenti bubbles. Keeping
$\mu>0$ fixed, they used the number $k$ of bubbles as a large
parameter to determine the concentration scale.

We now focus on dimension three. In this case the Talenti bubble
centered at the origin is
\[
 U_\delta(x)=\frac{3^{1/4}\sqrt{\delta}}{(\delta^2+|x|^2)^{1/2}},
 \qquad x\in\R^3,\quad \delta>0.
\]
Let $\Omega\subset\R^3$ be a smooth bounded connected domain. Researchers have also carried out extensive work on the following Neumann problem.
\begin{equation}\label{eq:pde}
 \begin{cases}
 -\Delta u+\mu u=u^5 &\text{in }\Omega,\\
 \partial_\nu u=0 &\text{on }\partial\Omega,
 \end{cases}
 \qquad \mu>0.
\end{equation}
Zhu~\cite{Zhu} proved the critical Lin--Ni conjecture on smooth bounded
convex domains in $\R^3$ by blow-up analysis. Wei and Xu~\cite{WX}
subsequently gave a proof based on a conformal change of metric and
integration by parts. Wang, Wei and Yan~\cite{WWYneg} showed that the
conjecture fails on certain nonconvex domains.
For a different range of the parameter, del Pino, Musso, Rom\'an and
Wei~\cite{DPMRW} identified a positive threshold depending on the
domain and constructed solutions with a single interior peak as
$\mu$ approaches this threshold from above.

These results suggest that the geometry of the boundary affects
whether nonconstant positive solutions exist for small $\mu>0$.
To study this dependence, let $(M,g)$ be a smooth compact
connected three-dimensional Riemannian manifold with smooth nonempty
boundary. We consider positive classical solutions of
\begin{equation}\label{eq:manifold}
 \begin{cases}
 -\Delta_g u+\mu u=u^5 &\text{in }M^\circ,\\
 \partial_\nu u=0 &\text{on }\partial M,
 \end{cases}
 \qquad \mu>0,
\end{equation}
where $\Delta_g=\operatorname{div}_g\nabla$ and $\nu$ is the outward
unit normal. For $M=\overline\Omega\subset\R^3$ with the induced
metric, \eqref{eq:manifold} reduces to \eqref{eq:pde}.

\medskip
\noindent\textbf{Question.} \emph{Can one characterize, in purely
geometric terms, the compact connected three-dimensional Riemannian
manifolds with smooth nonempty boundary on which the critical
Lin--Ni conjecture holds?}
\medskip

For $X,Y\in T_P\partial M$, we use the convention
\[
 \II_P(X,Y)=g(\nabla_X\nu,Y),\qquad
 H(P)=\tfrac12\tr_{g_{\partial M}}\II_P
     =\tfrac12\big(\kappa_1(P)+\kappa_2(P)\big),
\]
where $\kappa_1(P),\kappa_2(P)$ are the principal curvatures at $P$.
Thus the boundary of every ball in $\R^3$ has positive mean curvature.
We call $\partial M$ mean convex if $H\ge0$ on $\partial M$.

For smooth bounded domains $\Omega\subset\R^3$, Druet, Robert and
Wei~\cite{DRW} studied how the mean curvature of $\partial\Omega$
affects the existence of nonconstant positive solutions of
\eqref{eq:pde} for small $\mu>0$.
For $\mu_k\to0^+$, let $u_k$ solve \eqref{eq:pde} with $\mu=\mu_k$
and assume that, for some $\Lambda>0$,
\[
 \int_\Omega \bigl(|\nabla u_k|^2+\mu_k u_k^2\bigr)\,dx
 =\int_\Omega u_k^6\,dx\le\Lambda.
\]
They proved that, after passing to a subsequence,
blow-up can occur only at finitely many points $P\in\partial\Omega$
with $H(P)\le0$. In particular, if $H>0$ on $\partial\Omega$, every positive
solution of \eqref{eq:pde} satisfying $\int_\Omega u^6\,dx\le\Lambda$
is constant for $\mu>0$ small enough.

Inspired by these results, we study the relationship between the
mean curvature of $\partial M$ and the validity of the critical
Lin--Ni conjecture. We show that the sign of $\min_{\partial M}H$
alone determines whether the conjecture holds.

To describe the concentrating solutions, write $\Vol(M)=\int_M\dv$.
By Pigola and Veronelli~\cite[Theorem~A]{PVext}, we may extend $g$
smoothly across $\partial M$ to a Riemannian manifold
$(\widetilde M,\widetilde g)$ without boundary. For $P\in\partial M$,
let $r_P(x)=d_{\widetilde g}(P,x)$. Choose $r_0>0$ so that normal
coordinates centered at $P$ are defined for $r_P<4r_0$, uniformly in
$P$. Fix a smooth function $0\le\chi\le1$ equal to one on $[0,r_0]$
and zero on $[2r_0,\infty)$. Set
\[
 U_{\delta,P}(x)=\chi(r_P(x))
    \frac{3^{1/4}\sqrt\delta}{(\delta^2+r_P(x)^2)^{1/2}},
 \qquad x\in M,\quad \delta>0.
\]
Our main result is stated as follows.

\begin{theorem}\label{thm:existence}
Let $(M,g)$ be a smooth compact connected three-dimensional Riemannian
manifold with smooth nonempty boundary. There exists $\mu_0=\mu_0(M,g)>0$
such that, for every $0<\mu<\mu_0$, problem \eqref{eq:manifold} admits a
nonconstant positive solution if and only if
\[
 \min_{\partial M} H<0.
\]
If this minimum is negative, one can choose a solution $u_\mu$, a point
$P_\mu\in\partial M$ and a scale $\delta_\mu>0$ such that, as $\mu\to0^+$,
\begin{equation}\label{eq:exist-profile}
 \norm{u_\mu-U_{\delta_\mu,P_\mu}}_{H^1(M)}\to0,
 \qquad 0\le H(P_\mu)-\min_{\partial M}H\le C\mu,
\end{equation}
where $\delta_\mu$ satisfies
\begin{equation}\label{eq:exist-delta}
 \log\frac1{\delta_\mu}
 =\frac{4\pi}{\mu\Vol(M)\,|\min_{\partial M}H|}+O(1).
\end{equation}
\end{theorem}

Taking $M=\overline\Omega\subset\R^3$ with the induced metric in
Theorem~\ref{thm:existence}, we obtain the following answer to the
critical Lin--Ni problem in dimension three.

\begin{theorem}\label{thm:euclidean}
Let $\Omega\subset\R^3$ be a smooth bounded connected domain. There exists
$\mu_0=\mu_0(\Omega)>0$ such that, for every $0<\mu<\mu_0$, problem
\eqref{eq:pde} admits a nonconstant positive solution if and only if
\[
 \min_{\partial\Omega}H<0.
\]
\end{theorem}

We now briefly outline the main ideas and steps in the proof of
Theorem~\ref{thm:existence}, beginning with the construction of a
nonconstant positive solution by Lyapunov--Schmidt reduction.
Suppose that $\min_{\partial M}H<0$. For $P\in\partial M$, we add
a constant to $U_{\delta,P}$ to cancel the leading error in the
direction of the constant Neumann eigenfunction. In normal coordinates
centered at $P$, the metric differs from the standard metric on
$\R^3$ by $O(r_P^2)$. This changes the energy by $O(\delta)$, whereas the
quadratic part of the boundary graph gives a term of order
$\delta\log(1/\delta)$ when $H(P)\ne0$. After solving the projected
equation, we find that the reduced energy satisfies
\[
 F_\mu(\delta,P)=\frac{\sqrt3\,\pi^2}{8}
 -\frac{\pi\sqrt3}{2}\,\delta
 \left(H(P)\log\frac1\delta+\frac{4\pi}{\mu\Vol(M)}\right)
 +O(\delta),
\]
uniformly for $P\in\partial M$ and $0<\delta\le e^{-t_0/\mu}$
with $t_0>0$ fixed.

By comparing values of $F_\mu$, we find an interior maximum
$(\delta_\mu,P_\mu)$ with $\delta_\mu$ as in \eqref{eq:exist-delta}
and $H(P_\mu)\to\min_{\partial M}H$. This critical point yields
a nonconstant positive solution of \eqref{eq:manifold}.

To rule out nonconstant positive solutions, assume that $H\ge0$
on $\partial M$ and let $u$ be any positive solution of
\eqref{eq:manifold}.
We first bound the Dirichlet energy of $\log u$ by $\mu\Vol(M)$.
Since mean convexity alone does not determine the sign of the
boundary term in \eqref{eq:identity}, we use the divergence theorem
to control the integral involving the trace-free part of the
second fundamental form.

We then apply an $H^2$ estimate to $(\min_M u/u)^2$. Sobolev
embedding and integration of the equation give
$\max_M u\le C\mu^{1/4}$. For small $\mu>0$, the Poincar\'e
inequality forces $u$ to be constant.

\medskip
\noindent We now highlight the four main contributions of this paper.
\nopagebreak

\medskip
\noindent\hspace*{2em}\textbf{1.}\enspace Theorem~\ref{thm:existence} characterizes the compact connected
three-dimensional Riemannian manifolds with boundary on which the
critical Lin--Ni conjecture holds.
No sign condition on the Ricci or scalar curvature is required.
In particular, changing the metric in the interior while keeping
it fixed near the boundary preserves the validity of the conjecture.
It can, however, change the concentration scale through the volume
term in
\eqref{eq:exist-delta}. For closed manifolds, Brezis and
Li~\cite[Theorem~4]{BL} proved uniqueness for small $\mu$.

\medskip
\noindent\hspace*{2em}\textbf{2.}\enspace To the best of our knowledge, Theorem~\ref{thm:euclidean} gives
the first complete answer to the critical Lin--Ni problem in
dimension three. On any smooth bounded connected domain
$\Omega\subset\R^3$, the conjecture holds if and only if
$\min_{\partial\Omega}H\ge0$. No further assumptions on the shape
or topology of $\Omega$ are needed. A single point of negative
mean curvature suffices to produce a nonconstant positive solution
for every sufficiently small $\mu>0$. This dependence on the
geometry of the domain distinguishes dimension three from dimensions
four, five and six. Rey and Wei~\cite{RW} proved that the conjecture
fails on every smooth bounded domain in dimension five, and Wei, Xu
and Yang~\cite{WXY} proved the same result in dimensions four and~six.

\medskip
\noindent\hspace*{2em}\textbf{3.}\enspace Our construction requires no symmetry of $(M,g)$.
It suffices that $H$ be negative at one point of $\partial M$.
Several counterexamples to the critical Lin--Ni conjecture have
been constructed by Lyapunov--Schmidt reduction under strong
geometric assumptions on the domain. For example, Wang, Wei and
Yan~\cite{WWYneg,WWYconv} used rotational and reflection symmetries
to prescribe the relative positions of multiple peaks on or near
the boundary. Guo, Wu and Yuan~\cite{GWY} studied a related critical
Neumann system under similar symmetry assumptions.
We allow the center of a single bubble to vary over the entire boundary.
At a point where $H$ attains its negative minimum, the curvature
term in the reduced energy balances the term due to the constant
Neumann eigenfunction at the scale given by \eqref{eq:exist-delta}.
Maximizing the reduced energy over the center and the scale then
forces $P_\mu$ to approach the set of minima of $H$ as $\mu\to0^+$.
The minimum may be degenerate or attained on an open subset of
$\partial M$.

\medskip
\noindent\hspace*{2em}\textbf{4.}\enspace Our nonexistence result rules out nonconstant
positive solutions for all sufficiently small $\mu>0$ both on closed
three-dimensional manifolds and on those with mean-convex boundary.
The uniform estimate \eqref{eq:profile-uniform} rules out concentration
of positive solutions as $\mu\to0^+$. For domains in $\R^3$, we
extend the nonexistence result proved by Zhu~\cite{Zhu} and later
by Wei and Xu~\cite{WX} from convex domains to all mean-convex
domains. We also strengthen the three-dimensional result of
Druet, Robert and Wei~\cite{DRW} by allowing $H$ to vanish
and removing the a priori bound on the energy.

\medskip
This paper is organized as follows. In Section~\ref{sec:existence},
we construct solutions concentrating near a minimum of the boundary
mean curvature and prove \eqref{eq:exist-profile} and
\eqref{eq:exist-delta}. In Section~\ref{sec:rigidity}, we prove
that no nonconstant positive solution exists when $H\ge0$ and
$\mu>0$ is sufficiently small. This completes the proofs of
Theorems~\ref{thm:existence} and~\ref{thm:euclidean}.

\newpage
\section{Existence result and concentration phenomena}\label{sec:existence}

In this section, we prove the existence part of Theorem~\ref{thm:existence}.
More precisely, the following lemma gives a nonconstant positive
solution and describes the location and scale of its concentration.

\begin{lemma}\label{lem:existence}
Let $(M,g)$ be as in Theorem~\ref{thm:existence} and suppose that
$\min_{\partial M}H<0$. There exists $\mu_0=\mu_0(M,g)>0$ such
that, for every $0<\mu<\mu_0$, problem \eqref{eq:manifold} admits a
nonconstant positive solution $u_\mu$. The solutions $u_\mu$ can be
chosen together with points $P_\mu\in\partial M$ and scales
$\delta_\mu>0$ so that \eqref{eq:exist-profile} and \eqref{eq:exist-delta} hold as $\mu\to0^+$.
\end{lemma}

\begin{remark}
If $\{P\in\partial M:H(P)<0\}$ has at least $k$ connected components,
then \eqref{eq:manifold} admits at least $k$ distinct nonconstant positive
solutions for all sufficiently small $\mu>0$. Indeed, on each such
component $H$ attains a negative minimum and vanishes on its relative
boundary, if nonempty. We may therefore restrict the maximization in
the proof of Lemma~\ref{lem:existence} to the closure of each of $k$
components. The resulting solutions are distinct since their $L^6$
mass concentrates near disjoint sets of minima.
\end{remark}

Fix $(M,g)$ satisfying the assumptions of Lemma~\ref{lem:existence}.
To construct the solution, we use Lyapunov--Schmidt reduction.
We first add a constant to a boundary bubble and solve the projected
equation. We then choose the scale and center of the bubble by
maximizing the reduced energy.

For each $P\in\partial M$, choose an orthonormal basis of $T_P\widetilde M$
with $e_3=-\nu(P)$ and $\II_P(e_1,e_2)=0$. In the normal coordinates
\[
 X_P(x)=\exp_P^{\widetilde g}\left(\sum_{i=1}^3x_i e_i\right),
 \qquad x=(x',x_3),\quad x'=(x_1,x_2),
\]
we have $r_P(X_P(x))=|x|$, where $r_P$ is defined in
Section~\ref{sec:intro}. Write $g_{ij}$ for the coefficients of
$\widetilde g$ in these coordinates. Since the basis $\{e_i\}_{i=1}^3$
is orthonormal, $g_{ij}(0)=\delta_{ij}$, where $\delta_{ij}$ is the
Kronecker delta. The Christoffel symbols vanish at the origin in normal
coordinates. Hence metric compatibility gives
\[
 \partial_k g_{ij}(0)=\Gamma^j_{ki}(0)+\Gamma^i_{kj}(0)=0.
\]
Since $\det g(0)=1$, differentiation of the determinant yields
\[
 \left.\partial_k\sqrt{\det g(x)}\right|_{x=0}=\tfrac12\sum_{i=1}^3\partial_k g_{ii}(0)=0.
\]
The orthonormal frames of $T_P\widetilde M$ with $P\in\partial M$
form a compact set. Since the normal coordinate maps depend smoothly
on the point and the frame, the second derivatives of $g_{ij}$ and
$\sqrt{\det g}$ are uniformly bounded for $|x|\le 3r_0$.
Taylor's theorem therefore gives, uniformly for $P\in\partial M$,
\begin{equation}\label{eq:exist-metric}
 g_{ij}(x)=\delta_{ij}+O(|x|^2),\quad
 \partial_k g_{ij}(x)=O(|x|),\quad
 \sqrt{\det g(x)}=1+O(|x|^2).
\end{equation}

Near $P$ the interior of
$M$ is given by $x_3>h(x')$. Since the Christoffel symbols vanish at
the origin and $\nu(P)=-e_3$, we have
$\partial_{ij}h(0)=\II_P(e_i,e_j)$ for $i,j=1,2$. Hence
\[
 h(x')=\tfrac12\big(\kappa_1(P)x_1^2+\kappa_2(P)x_2^2\big)
              +O(|x'|^3).
\]
By compactness, we may choose $r_0$ so that this graph represents
the boundary in the coordinate ball of radius $3r_0$ and the $C^3$
bound on $h$ is independent of $P$. In these coordinates we use
the same formula for $U_{\delta,P}$ on both sides of the boundary.

For $1\le q<\infty$ and $v\in L^q(M)$, we write
\[
 \norm{v}_q:=\norm{v}_{L^q(M)}
 =\left(\int_M |v(x)|^q\dv\right)^{1/q}.
\]
On $H^1(M)$ we use the inner product and the functional
\[
 (v,w)_\mu=\int_M(\langle\nabla v,\nabla w\rangle_g+\mu vw)\dv,
 \qquad J_\mu(v)=\frac12\norm{v}_\mu^2-\frac16\int_M(v_+)^6\dv,
\]
where $\norm{v}_\mu^2=(v,v)_\mu$ and $v_+=\max\{v,0\}$. We use this
inner product to identify $H^1(M)$ with its dual. Throughout this
section, $\nabla J_\mu$ denotes the gradient of $J_\mu$ with respect to
the inner product $(\cdot,\cdot)_\mu$.

Fix $t_0>0$. All estimates in the reduction are uniform for
\begin{equation}\label{eq:exist-range}
 P\in\partial M,\qquad 0<\delta\le \exp(-t_0/\mu),
 \qquad \mu\to0^+.
\end{equation}
In particular, $\delta^\alpha\mu^{-\beta}\to0$ for any fixed
$\alpha,\beta>0$. Define
\begin{equation}\label{eq:exist-W}
 U(x):=U_{\delta,P}(x)
 =\frac{3^{1/4}\sqrt\delta\,\chi(r_P(x))}{(\delta^2+r_P(x)^2)^{1/2}},
 \qquad b=\frac{2\pi\,3^{1/4}\sqrt\delta}{\mu\Vol(M)}.
\end{equation}
We choose $b$ so that $\mu b\Vol(M)$ equals the leading term of
$\int_M U^5\dv$ in \eqref{eq:exist-mass} below. We take $W=U+b$
as our approximate solution.

\begin{lemma}\label{lem:exist-error}
For $(\delta,P)$ in the range \eqref{eq:exist-range}, we have
\begin{equation}\label{eq:exist-error}
 \norm{\nabla J_\mu(W)}_\mu\le C\sqrt\delta .
\end{equation}
Moreover,
\begin{equation}\label{eq:exist-energy}
 J_\mu(W)=\frac{\sqrt3\,\pi^2}{8}
 -\frac{\pi\sqrt3}{2}\,\delta
 \left(H(P)\log\frac1\delta+\frac{4\pi}{\mu\Vol(M)}\right)+O(\delta).
\end{equation}
\end{lemma}

\begin{proof}
Since the graph $x_3=h(x')$ is tangent to the plane $x_3=0$ at the
origin, we have $h(0)=0$ and $\nabla h(0)=0$. Then Taylor's expansion gives
\[
 |h(x')|\le C|x'|^2 \qquad \text{for } |x'|<r_0.
\]
For $q=5,6$, we compare the integral of $U^q$ over $M$ with that of
$U_\delta^q$ over $\R^3_+=\{x_3>0\}$. Put $a=r_0/2$ and
$Q_a=\{|x'|<a,\ |x_3|<a\}$. Then $U(X_P(x))=U_\delta(x)$ on $Q_a$.
Taking $r_0$ sufficiently small, we have $|h(x')|<a$ for $|x'|<a$.
Since $q>3$,
\[
 \int_{M\setminus X_P(Q_a)}U^q\dv
 +\int_{\R^3\setminus Q_a}U_\delta^q\,dx
 \le C\delta^{q/2}.
\]
By Fubini's theorem and \eqref{eq:exist-metric},
\begin{align*}
 \int_M U^q\dv-\int_{\R^3_+}U_\delta^q\,dx
 &=-\int_{|x'|<a}\int_0^{h(x')} U_\delta^q\,dx_3\,dx'\\
 &\quad+O\left(\int_{Q_a}|x|^2U_\delta^q\,dx+\delta^{q/2}\right).
\end{align*}
Since $U_\delta(x',x_3)\le U_\delta(x',0)$, for $r=|x'|<a$ we have
\[
 \left|\int_0^{h(x')} U_\delta^q\,dx_3\right|
 \le |h(x')|\,U_\delta(x',0)^q
 \le C\delta^{q/2}\frac{r^2}{(\delta+r)^q}.
\]
Using polar coordinates in $\R^2$ and $\R^3$, respectively, we obtain
\begin{align*}
 \left|\int_M U^q\dv-\int_{\R^3_+}U_\delta^q\,dx\right|
 &\le C\delta^{q/2}\left(1+\int_0^a\frac{r^3}{(\delta+r)^q}\,dr
              +\int_0^{r_0}\frac{\rho^4}{(\delta+\rho)^q}\,d\rho\right)\\
 &\le C\delta^{q/2}+C\delta^{4-q/2}
        \int_0^{r_0/\delta}\frac{s^3}{(1+s)^q}\,ds\\
 &\le C\delta^{4-q/2}.
\end{align*}
Here we used $\rho^4\le r_0\rho^3$ and $q>4$. Evaluating the two
half-space integrals gives
\begin{equation}\label{eq:exist-mass}
 \int_M U^5\dv=2\pi 3^{1/4}\sqrt\delta+O(\delta^{3/2}),
 \qquad
 \int_M U^6\dv=\frac{3\sqrt3\,\pi^2}{8}+O(\delta).
\end{equation}
By \eqref{eq:exist-W}, we also have
\begin{equation}\label{eq:exist-norms}
 \norm{U}_2+\norm{U^4}_{6/5}\le C\sqrt\delta,\qquad
 \int_M U^4\dv\le C\delta.
\end{equation}

We now prove \eqref{eq:exist-error}. Let $v\in H^1(M)$ and set
$\bar v=\Vol(M)^{-1}\int_M v\dv$.
Then Poincar\'e's inequality gives
\[
 \norm{v-\bar v}_{H^1(M)}\le C\norm{\nabla v}_2.
\]
Applying the Sobolev and trace inequalities to $v-\bar v$ and the
Cauchy--Schwarz inequality to $\int_M v\dv$, we obtain
\begin{equation}\label{eq:exist-zero-mean}
 \norm{v-\bar v}_6+\norm{v-\bar v}_{L^4(\partial M)}
 \le C\norm{\nabla v}_2\le C\norm{v}_\mu
\end{equation}
and
\begin{equation}\label{eq:exist-mean}
 |\bar v|\le \Vol(M)^{-1/2}\norm{v}_2
 \le (\mu\Vol(M))^{-1/2}\norm{v}_\mu.
\end{equation}
We first estimate the error in the equation for $U$. For
$0<r_P<r_0$, Gauss' lemma and \eqref{eq:exist-metric} give
\[
 |\nabla r_P|=1,\qquad \Delta_g r_P=\frac{2}{r_P}+O(r_P).
\]
Since $U_\delta$ solves $-\Delta U_\delta=U_\delta^5$ in $\R^3$, for $0<r_P<r_0$ we have
\[
 -\Delta_g U-U^5=-\left(\Delta_g r_P-\frac{2}{r_P}\right)
                          \partial_{r_P}U .
\]
On $r_0\le r_P\le2r_0$, the function $U$ and its derivatives up to
order two are $O(\sqrt\delta)$. Consequently,
\begin{equation}\label{eq:exist-residual}
 |-\Delta_g U-U^5|\le\frac{C\sqrt\delta}{\delta+r_P},
 \qquad \norm{-\Delta_g U-U^5}_{6/5}\le C\sqrt\delta .
\end{equation}
On $x_3=h(x')$ the outward unit normal is
$\nabla(h-x_3)/|\nabla(h-x_3)|$. Since
$r_P\nabla r_P=\sum_i x_i\partial_{x_i}$, we have
\[
 r_P\partial_\nu r_P
 =\frac{x'\cdot Dh(x')-h(x')}{|\nabla(h-x_3)|}=O(|x'|^2).
\]
Differentiating \eqref{eq:exist-W} in the normal direction gives
\begin{equation}\label{eq:exist-normal}
 |\partial_\nu U|\le\frac{C\sqrt\delta}{\delta+r_P},
 \qquad \norm{\partial_\nu U}_{L^{4/3}(\partial M)}\le C\sqrt\delta .
\end{equation}
Integrating by parts against $v-\bar v$, we find
\begin{align*}
 J_\mu'(W)[v]
 &=\int_M(-\Delta_g U-U^5)(v-\bar v)\dv
       +\int_{\partial M}\partial_\nu U\,(v-\bar v)\ds\\
 &\quad+\mu\int_M Uv\dv
       +\left(\mu b\Vol(M)-\int_M U^5\dv\right)\bar v
       -\int_M(W^5-U^5)v\dv .
\end{align*}
By H\"older's inequality and
\eqref{eq:exist-zero-mean}--\eqref{eq:exist-normal},
\begin{equation}\label{eq:exist-boundary-term}
 \begin{aligned}
 &\left|\int_M(-\Delta_g U-U^5)(v-\bar v)\dv\right|
   +\left|\int_{\partial M}\partial_\nu U\,(v-\bar v)\ds\right|\\
 &\quad\le\norm{-\Delta_g U-U^5}_{6/5}\norm{v-\bar v}_6
  +\norm{\partial_\nu U}_{L^{4/3}(\partial M)}
       \norm{v-\bar v}_{L^4(\partial M)}\\
 &\quad\le C\sqrt\delta\,\norm{v}_\mu .
 \end{aligned}
\end{equation}
By the Cauchy--Schwarz inequality, \eqref{eq:exist-norms} and
$\sqrt{\mu}\,\norm{v}_2\le\norm{v}_\mu$, we have
\begin{equation}\label{eq:exist-mass-term}
 \left|\mu\int_M Uv\dv\right|
 \le\mu\norm{U}_2\norm{v}_2
 \le C\sqrt{\mu\delta}\,\norm{v}_\mu.
\end{equation}
By the definition of $b$ and \eqref{eq:exist-mass},
\[
 \mu b\Vol(M)-\int_M U^5\dv
 =2\pi\,3^{1/4}\sqrt{\delta}-\int_M U^5\dv
 =O(\delta^{3/2}).
\]
Combining this equality with \eqref{eq:exist-mean}, we obtain
\begin{equation}\label{eq:exist-mean-term}
 \left|\left(\mu b\Vol(M)-\int_M U^5\dv\right)\bar v\right|
 \le C\delta^{3/2}|\bar v|
 \le C\frac{\delta^{3/2}}{\sqrt{\mu}}\,\norm{v}_\mu.
\end{equation}
Finally, $0\le W^5-U^5\le C(bU^4+b^5)$ and
$\norm{v}_6\le C\mu^{-1/2}\norm{v}_\mu$. Thus \eqref{eq:exist-norms}
and \eqref{eq:exist-range} give
\begin{equation}\label{eq:exist-nonlinear-term}
 \left|\int_M(W^5-U^5)v\dv\right|
 \le C\mu^{-1/2}(b\sqrt\delta+b^5)\norm{v}_\mu
 =o(\sqrt\delta)\norm{v}_\mu .
\end{equation}
It follows from \eqref{eq:exist-boundary-term}--\eqref{eq:exist-nonlinear-term}
that $|J_\mu'(W)[v]|\le C\sqrt{\delta}\,\norm{v}_\mu$,
which proves \eqref{eq:exist-error}.

We next compute the term in the energy that depends on $H(P)$.
By Gauss' lemma, for $x\in Q_a$ we have
\[
 |\nabla U|_g^2(X_P(x))=|\nabla U_\delta(x)|^2
 =\frac{\sqrt3\,\delta |x|^2}{(\delta^2+|x|^2)^3}.
\]
The error due to the volume element in \eqref{eq:exist-metric} is
bounded by
\[
 C\int_{Q_a}|x|^2|\nabla U_\delta|^2\,dx
 \le C\delta\int_0^{r_0}\frac{\rho^6}{(\delta^2+\rho^2)^3}\,d\rho
 \le C\delta.
\]
Moreover,
\[
 \int_{M\setminus X_P(Q_a)}|\nabla U|_g^2\dv
 +\int_{\R^3\setminus Q_a}|\nabla U_\delta|^2\,dx\le C\delta .
\]
Since $M^\circ$ is given by $x_3>h(x')$ in $Q_a$, Fubini's theorem gives
\[
 \int_M|\nabla U|_g^2\dv-\int_{\R^3_+}|\nabla U_\delta|^2\,dx
 =-\int_{|x'|<a}\int_0^{h(x')}|\nabla U_\delta(x',x_3)|^2\,dx_3\,dx'
    +O(\delta).
\]

We compare the inner integral with $h(x')|\nabla U_\delta(x',0)|^2$.
For $r=|x'|<a$, direct differentiation gives
\[
 \partial_3\bigl(|\nabla U_\delta(x)|^2\bigr)
 =\frac{2\sqrt3\,\delta x_3(\delta^2-2|x|^2)}{(\delta^2+|x|^2)^4}.
\]
Since $|x_3|\le |x|$ and $|x|\ge r$, the mean value theorem yields
\[
 \bigl||\nabla U_\delta(x',x_3)|^2-|\nabla U_\delta(x',0)|^2\bigr|
 \le |x_3|\sup_{|t|\le |x_3|}
       \bigl|\partial_3(|\nabla U_\delta|^2)(x',t)\bigr|
 \le \frac{C\delta |x_3|}{(\delta+r)^5}.
\]
Since $|h(x')|\le Cr^2$, it follows that
\begin{align*}
 \left|\int_0^{h(x')}|\nabla U_\delta(x',x_3)|^2\,dx_3
       -h(x')|\nabla U_\delta(x',0)|^2\right|
 &\le \frac{C\delta |h(x')|^2}{(\delta+r)^5}
 \le \frac{C\delta r^4}{(\delta+r)^5}.
\end{align*}
Thus the integral of this error over $|x'|<a$ is bounded by
\[
 C\delta\int_0^a\frac{r^5}{(\delta+r)^5}\,dr\le C\delta .
\]
It follows that
\[
 \int_M|\nabla U|_g^2\dv-\int_{\R^3_+}|\nabla U_\delta|^2\,dx
 =-\int_{|x'|<a} h(x')|\nabla U_\delta(x',0)|^2\,dx'+O(\delta).
\]

To express this integral in terms of the principal curvatures at $P$,
we now use the quadratic part of $h$.
By Taylor's expansion at the origin, we have
\[
 \left|h(x')-\tfrac12\bigl(\kappa_1(P)x_1^2+\kappa_2(P)x_2^2\bigr)\right|
 \le \frac{r^3}{6}\sup_{|y'|\le r}|D^3h(y')|
 \le Cr^3.
\]
Evaluating $|\nabla U_\delta|^2$ at $x_3=0$ and using
$(\delta+r)^2\le 2(\delta^2+r^2)$, we find
\begin{align*}
 \left|h(x')-\tfrac12\bigl(\kappa_1(P)x_1^2+\kappa_2(P)x_2^2\bigr)\right|
 \,|\nabla U_\delta(x',0)|^2
 &\le Cr^3\,\frac{\sqrt3\,\delta r^2}{(\delta^2+r^2)^3}\le \frac{C\delta r^3}{(\delta+r)^4}.
\end{align*}
The integral of this error is bounded by
\[
 C\delta\int_0^a\frac{r^4}{(\delta+r)^4}\,dr\le C\delta .
\]
With $x'=r(\cos\theta,\sin\theta)$ and $2H(P)=\kappa_1(P)+\kappa_2(P)$,
we find
\begin{align*}
 &\int_M|\nabla U|_g^2\dv-\int_{\R^3_+}|\nabla U_\delta|^2\,dx\\
 &\qquad=-\pi\sqrt3\,H(P)\delta
     \int_0^a\frac{r^5}{(\delta^2+r^2)^3}\,dr+O(\delta).
\end{align*}
Setting $r=\delta s$, we obtain
\[
 \int_0^{a}\frac{r^5}{(\delta^2+r^2)^3}\,dr
 =\int_0^{a/\delta}\frac{s^5}{(1+s^2)^3}\,ds
 =\log\frac1\delta+O(1),
\]
since $s^5/(1+s^2)^3=s^{-1}+O(s^{-3})$ as $s\to\infty$.
Using \eqref{eq:exist-mass}--\eqref{eq:exist-norms} and
$\int_{\R^3_+}|\nabla U_\delta|^2\,dx=\int_{\R^3_+}U_\delta^6\,dx$,
we obtain
\[
 J_\mu(U)=\frac{\sqrt3\,\pi^2}{8}
       -\frac{\pi\sqrt3}{2}H(P)\delta\log\frac1\delta+O(\delta).
\]
Finally, expanding $(U+b)^6$ and using \eqref{eq:exist-mass} gives
\begin{align*}
 J_\mu(W)-J_\mu(U)
 &=b\left(\mu\int_M U\dv-\int_M U^5\dv\right)
      +\frac{\mu\Vol(M)}{2}b^2+O(b^2\delta+b^6)\\
 &=-\frac{\mu\Vol(M)}{2}b^2+O(\delta)
 =-\frac{2\pi^2\sqrt3}{\Vol(M)}\frac{\delta}{\mu}+O(\delta).
\end{align*}
Here $\mu b\int_M U\dv=O(\delta)$ and $b^2\delta+b^6=o(\delta)$ by
\eqref{eq:exist-range} and \eqref{eq:exist-norms}. This proves
\eqref{eq:exist-energy}.
\end{proof}

Let $P=P(s_1,s_2)$ be a local parametrization of $\partial M$.
For $q=(q_0,q_1,q_2)=(\delta,s_1,s_2)$, put
\[
 Z_j=\delta\,\partial_{q_j}U,\qquad
 K_{\delta,P}=\operatorname{span}\{Z_0,Z_1,Z_2\}.
\]
We write $K$ for $K_{\delta,P}$ when the parameters are clear.
This space is independent of the choice of local coordinates on $\partial M$.

Let $\Pi^\perp\colon H^1(M)\to K^\perp$ denote the orthogonal
projection with respect to the inner product $(\cdot,\cdot)_\mu$.
For $v\in H^1(M)$, $\Pi^\perp v$ is uniquely determined by
\[
 v-\Pi^\perp v\in K,\qquad
 (\Pi^\perp v,Z_j)_\mu=0\quad (j=0,1,2).
\]
Define $L$ by
\[
 (Lv,w)_\mu:=(v,w)_\mu-5\int_M U^4vw\dv .
\]
From \eqref{eq:exist-mass}--\eqref{eq:exist-mean}, we get
\begin{equation}\label{eq:exist-weight}
 \int_M U^4v^2\dv
 \le 2\norm{U}_6^4\norm{v-\bar v}_6^2
      +2\bar v^2\int_M U^4\dv
 \le C(1+\delta/\mu)\norm{v}_\mu^2 .
\end{equation}
For a bounded linear operator $T\colon H^1(M)\to H^1(M)$,
we define its operator norm by
\[
 \norm{T}_{\rm op}
 :=\sup_{\norm{v}_\mu=1}\norm{Tv}_\mu
 =\sup_{\norm{v}_\mu=\norm{w}_\mu=1}|(Tv,w)_\mu|.
\]
By \eqref{eq:exist-weight} and the Cauchy--Schwarz inequality,
$\norm{L}_{\rm op}\le C$ uniformly in the range \eqref{eq:exist-range}.

\begin{lemma}\label{lem:exist-inverse}
For all sufficiently small $\mu>0$ and all $(\delta,P)$ in
\eqref{eq:exist-range}, the operator
$\Pi^\perp L\colon K^\perp\to K^\perp$ is invertible and
\begin{equation}\label{eq:exist-inverse}
 \norm{v}_\mu\le C\norm{\Pi^\perp Lv}_\mu
 \qquad\text{for all }v\in K^\perp .
\end{equation}
\end{lemma}

\begin{proof}
We first identify the kernel of the limiting equation. For the standard
bubble of unit scale centered at the origin, write
$U_*(y)=3^{1/4}(1+|y|^2)^{-1/2}$. The solutions of
\begin{equation}\label{eq:exist-half}
 -\Delta z=5U_*^4z\quad\text{in }\R^3_+,\qquad
 \partial_{y_3}z=0\quad\text{on }\{y_3=0\},
\end{equation}
with $z\in L^6(\R^3_+)$ and $\nabla z\in L^2(\R^3_+)$ are spanned by
\[
 z_0=-\tfrac12 U_*-y\cdot\nabla U_*,\qquad
 z_i=-\partial_{y_i}U_*\quad(i=1,2).
\]
Indeed, writing $y'=(y_1,y_2)$, we extend $z$ evenly across $\{y_3=0\}$
by setting $\widetilde z(y',y_3)=z(y',|y_3|)$. Then
$\widetilde z\in D^{1,2}(\R^3)$. For any $\psi\in C_c^\infty(\R^3)$, testing
\eqref{eq:exist-half} with $\psi(y',y_3)+\psi(y',-y_3)$ gives
\[
 \int_{\R^3}\nabla\widetilde z\cdot\nabla\psi\,dy
 =5\int_{\R^3}U_*^4\widetilde z\,\psi\,dy.
\]
By the nondegeneracy of the standard bubble in $\R^3$
(see \cite[Lemma~A1]{BE} and \cite[Theorem~1.1]{PV} with $p=2$ and $N=3$),
\[
 \widetilde z\in\operatorname{span}\{z_0,z_1,z_2,\partial_{y_3}U_*\}.
\]
Since $\widetilde z$ is even in $y_3$, the coefficient of the odd
function $\partial_{y_3}U_*$ vanishes. The remaining functions
$z_0,z_1,z_2$ are even in $y_3$ and hence satisfy the Neumann
condition in \eqref{eq:exist-half}.

We next compute the derivatives of $U$ with respect to the center.
At the point under consideration choose the local parameters so that
$\partial_{s_i}P=e_i$ for $i=1,2$. For fixed $\xi=X_P(x)$ with
$|x|<3r_0$, the first variation of the squared distance gives
\[
 \partial_{s_i}\!\left(\tfrac12 r_P(\xi)^2\right)
 =-\left\langle(\exp_P^{\widetilde g})^{-1}\xi,e_i
    \right\rangle_{\widetilde g}=-x_i .
\]
Thus $Z_i(X_P(x))=-\delta\partial_{x_i}(U\circ X_P)(x)$ for $i=1,2$.
This identity includes the derivative of the cutoff and requires no
smooth choice of principal directions as $P$ varies. With $x=\delta y$
and $\widehat Z_j(y)=\sqrt\delta\,Z_j(X_P(\delta y))$, we obtain
\begin{equation}\label{eq:exist-rescale}
 \widehat Z_0(y)=\chi(\delta|y|)z_0(y),\qquad
 \widehat Z_i(y)=-\partial_{y_i}\big(\chi(\delta|y|)U_*(y)\big)
 \quad(i=1,2).
\end{equation}

In these coordinates we have
\begin{equation}\label{eq:exist-Z-bounds}
 \begin{aligned}
 |D_x^\ell(Z_i\circ X_P)(x)|
 &\le\frac{C\sqrt\delta}{(\delta+|x|)^{1+\ell}}
       &&(0\le\ell\le2),\\
 |D_x^\ell((\delta\partial_{q_j}Z_i)\circ X_P)(x)|
 &\le\frac{C\sqrt\delta}{(\delta+|x|)^{1+\ell}}
       &&(0\le\ell\le1).
 \end{aligned}
\end{equation}
Here $0\le i,j\le2$ and the parameter derivatives are taken at a
fixed point of $M$. Indeed, $r_P(\xi)^2$ is smooth near the diagonal.
Its first derivatives in $P$ and $\xi$ are $O(r_P)$, and its second
and third derivatives are bounded. Hence derivatives of order
$\ell\le3$ of $(\delta^2+r_P^2)^{-1/2}$ are bounded by
$C(\delta+r_P)^{-1-\ell}$. Each parameter derivative in
\eqref{eq:exist-Z-bounds} is multiplied by $\delta$, and derivatives
of $\chi$ are supported away from $P$. Differentiating
\eqref{eq:exist-W} gives \eqref{eq:exist-Z-bounds}. In particular,
\begin{equation}\label{eq:exist-Z-norms}
 \norm{Z_i}_2\le C\sqrt\delta,\qquad
 \norm{Z_i}_\mu+\norm{\delta\partial_{q_j}Z_i}_\mu\le C.
\end{equation}

Put
\[
 \Omega_{\delta,P}=\{y\in\R^3:|\delta y|<3r_0,\ X_P(\delta y)\in M\},
 \qquad g_{\delta,P}(y)=(g_{ij}(\delta y))_{i,j=1}^3 .
\]
Since $h(\delta y')/\delta=O(\delta|y'|^2)$, we have
$\mathbf1_{\Omega_{\delta,P}}\to\mathbf1_{\R^3_+}$ almost everywhere
as $\delta\to0^+$, even if $P$ varies. Extend the rescaled functions
by zero outside the coordinate ball. By \eqref{eq:exist-rescale}
and \eqref{eq:exist-Z-bounds},
\[
 \nabla\widehat Z_j(y)\to\nabla z_j(y),\qquad
 |\nabla\widehat Z_j(y)|\le C(1+|y|)^{-2}.
\]
Thus dominated convergence and \eqref{eq:exist-metric} give
\begin{equation}\label{eq:exist-strong}
 \mathbf1_{\Omega_{\delta,P}}\sqrt{\det g_{\delta,P}}\,
 g_{\delta,P}^{-1}\nabla\widehat Z_j
 \longrightarrow\mathbf1_{\R^3_+}\nabla z_j
 \quad\text{in }L^2(\R^3).
\end{equation}
Here the left-hand side is set equal to zero outside $\Omega_{\delta,P}$.
Changing variables and using \eqref{eq:exist-Z-norms}, we obtain
\begin{equation}\label{eq:exist-gram}
 (Z_i,Z_j)_\mu
 =\int_{\R^3_+}\nabla z_i\cdot\nabla z_j\,dy+o(1).
\end{equation}
For every $\xi=(\xi_0,\xi_1,\xi_2)^T\in\R^3\setminus\{0\}$, we have
\[
 \xi^T\!\left(\int_{\R^3_+}\nabla z_i\cdot\nabla z_j\,dy\right)_{i,j=0}^2\!\xi
 =\int_{\R^3_+}\left|\sum_{j=0}^2\xi_j\nabla z_j\right|^2\,dy>0,
\]
since $z_0,z_1,z_2$ are linearly independent and vanish at infinity.
We claim that
\begin{equation}\label{eq:exist-LZ}
 \norm{LZ_j}_\mu\le C\sqrt{\delta/\mu}=o(1).
\end{equation}
Indeed, since $\chi(|x|)=1$ for $|x|<r_0$, \eqref{eq:exist-half} and
\eqref{eq:exist-rescale} give
\[
 -\Delta_x(Z_j\circ X_P)=5U_\delta^4(Z_j\circ X_P)
 \quad\text{in }B_{r_0}(0)\subset\R^3,
\]
where $\Delta_x=\sum_{i=1}^3\partial_{x_i}^2$.
Writing $Z_j$ in these coordinates, we deduce from
\eqref{eq:exist-metric} and \eqref{eq:exist-Z-bounds} that
\[
 |-\Delta_g Z_j-5U^4Z_j|
 \le C\big(|x|^2|D_x^2 Z_j|+|x||D_x Z_j|\big)
 \le\frac{C\sqrt\delta}{\delta+|x|}.
\]
By \eqref{eq:exist-rescale}, $Z_j$ is even in $x_3$. On the graph
$x_3=h(x')$, the coordinate components of $\nu$ are
$-e_3+O(|x'|)$. Since $\partial_3Z_j(x',0)=0$ and $|h(x')|\le C|x'|^2$,
the mean value theorem gives
\[
 |\partial_\nu Z_j|
 \le C|x'||D_x Z_j|+C|x'|^2
       \sup_{|t|\le |h(x')|}|D_x^2 Z_j(x',t)|
 \le\frac{C\sqrt\delta}{\delta+|x'|}.
\]
On $r_0\le r_P\le2r_0$ both errors are $O(\sqrt\delta)$. Therefore
\[
 \norm{-\Delta_g Z_j-5U^4Z_j}_{6/5}
       +\norm{\partial_\nu Z_j}_{L^{4/3}(\partial M)}\le C\sqrt\delta .
\]
For every $v\in H^1(M)$, integration by parts yields
\begin{align*}
 (LZ_j,v)_\mu
 &=\int_M(-\Delta_g Z_j-5U^4Z_j)v\dv
   +\int_{\partial M}\partial_\nu Z_j\,v\ds+\mu\int_M Z_jv\dv .
\end{align*}
By \eqref{eq:exist-zero-mean} and \eqref{eq:exist-mean},
\[
 \norm{v}_6+\norm{v}_{L^4(\partial M)}
 \le C\mu^{-1/2}\norm{v}_\mu .
\]
H\"older's inequality and \eqref{eq:exist-Z-norms} give
$|(LZ_j,v)_\mu|\le C\sqrt{\delta/\mu}\,\norm{v}_\mu$,
which proves \eqref{eq:exist-LZ}.

We prove \eqref{eq:exist-inverse} by contradiction, adapting the
compactness argument in \cite[proof of Proposition~3.2]{PST}.
Suppose there exist $\mu_k\to0^+$, $(\delta_k,P_k)$
as in \eqref{eq:exist-range}, and $v_k\in K_{\delta_k,P_k}^\perp$ such that
\[
 \norm{v_k}_{\mu_k}=1,\qquad \norm{\Pi_k^\perp L_kv_k}_{\mu_k}=o(1).
\]
By self-adjointness and \eqref{eq:exist-gram}--\eqref{eq:exist-LZ},
\[
 \norm{L_kv_k}_{\mu_k}
 \le \norm{\Pi_k^\perp L_kv_k}_{\mu_k}
    +C\sum_{j=0}^2 |(v_k,L_kZ_{j,k})_{\mu_k}|=o(1).
\]

Reflection in boundary charts and a partition of unity give a bounded
extension operator $\mathcal E\colon H^1(M)\to H^1(\widetilde M)$.
Choose $\eta\in C_c^\infty([0,3r_0))$ equal to one on $[0,2r_0]$.
Write $\Omega_k=\Omega_{\delta_k,P_k}$, $g_k=g_{\delta_k,P_k}$ and set
\[
 w_k(y)=\sqrt{\delta_k}\,\eta(\delta_k|y|)\,
          \mathcal E(v_k-\bar v_k)(X_{P_k}(\delta_k y)),
\]
extended by zero outside the coordinate ball. By Poincar\'e's inequality
and \eqref{eq:exist-mean},
\[
 \norm{\nabla w_k}_{L^2(\R^3)}+\norm{w_k}_{L^6(\R^3)}\le C,
 \qquad \sqrt{\delta_k}\,|\bar v_k|\le C\sqrt{\delta_k/\mu_k}=o(1).
\]
The compact embedding recalled in \cite[Appendix]{BE} gives, along a subsequence,
\[
 w_k\rightharpoonup w\quad\text{in }D^{1,2}(\R^3),\qquad
 w_k\to w\quad\text{in }L^2(\R^3,U_*^4\,dy).
\]
Indeed, the convergence is strong in $L^2$ on bounded sets, and
H\"older's inequality controls the integral outside a large ball
since $U_*^4\in L^{3/2}(\R^3)$. On the support of the rescaled bubble
in $\Omega_k$, we have
$\sqrt{\delta_k}\,v_k(X_{P_k}(\delta_k y))=w_k+\sqrt{\delta_k}\,\bar v_k$.
Since $U_*^4\in L^1(\R^3)$, it follows from $(L_kv_k,v_k)_{\mu_k}=o(1)$
that
\begin{equation}\label{eq:exist-nonzero}
 \begin{aligned}
 1&=5\lim_{k\to\infty}\int_{\Omega_k}
      \chi(\delta_k|y|)^4 U_*^4(w_k+\sqrt{\delta_k}\,\bar v_k)^2
        \sqrt{\det g_k}\,dy\\
  &=5\int_{\R^3_+}U_*^4w^2\,dy .
 \end{aligned}
\end{equation}

For $\psi\in C_c^\infty(\R^3)$, set
$\psi_k(X_{P_k}(\delta_k y))=\delta_k^{-1/2}\psi(y)$ and extend
$\psi_k$ by zero. For large $k$ its support lies in the coordinate
ball. Since $\norm{\psi_k}_{\mu_k}=O(1)$ and $\norm{\psi_k}_2=O(\delta_k)$,
passing to the limit in $(L_kv_k,\psi_k)_{\mu_k}=o(1)$ gives
\[
 \int_{\R^3_+}\nabla w\cdot\nabla\psi\,dy
 =5\int_{\R^3_+}U_*^4w\psi\,dy.
\]
Similarly, \eqref{eq:exist-strong} and $(v_k,Z_{j,k})_{\mu_k}=0$ yield
\[
 \int_{\R^3_+}\nabla w\cdot\nabla z_j\,dy=0
 \qquad(j=0,1,2).
\]
By the characterization of the solutions of \eqref{eq:exist-half},
$w=0$ on $\R^3_+$, contradicting \eqref{eq:exist-nonzero}.
This proves \eqref{eq:exist-inverse}.

By \eqref{eq:exist-inverse}, $\Pi^\perp L$ is injective on $K^\perp$
and has closed range. If $\varphi\in K^\perp$ is orthogonal to this range,
then the self-adjointness of $L$ gives
\[
 (v,\Pi^\perp L\varphi)_\mu=(\Pi^\perp Lv,\varphi)_\mu=0
 \qquad\text{for all }v\in K^\perp.
\]
Thus $\Pi^\perp L\varphi=0$, so $\varphi=0$. Hence the range is both
closed and dense in $K^\perp$ and equals $K^\perp$. This proves that
$\Pi^\perp L\colon K^\perp\to K^\perp$ is invertible.
\end{proof}

With the inverse obtained in Lemma~\ref{lem:exist-inverse}, we can now
solve the projected equation. The next lemma reduces the construction
of a solution of \eqref{eq:manifold} to finding a critical point of a
function of $\delta$ and $P$.

\begin{lemma}\label{lem:exist-reduction}
For all sufficiently small $\mu>0$ and all $(\delta,P)$ in
\eqref{eq:exist-range}, there exists $\phi=\phi_{\delta,P}\in K^\perp$
such that
\begin{equation}\label{eq:exist-projection}
 \Pi^\perp\nabla J_\mu(W+\phi)=0,\qquad
 \norm{\phi}_\mu\le C\sqrt\delta .
\end{equation}
For each sufficiently small $\mu>0$, the map
\[
 (\delta,P)\in (0,e^{-t_0/\mu})\times\partial M
 \longmapsto \phi_{\delta,P}\in H^1(M)
\]
is of class $C^2$. The reduced energy $F_\mu(\delta,P)=J_\mu(W+\phi)$ satisfies
\begin{equation}\label{eq:exist-reduced}
 F_\mu(\delta,P)=\frac{\sqrt3\,\pi^2}{8}
 -\frac{\pi\sqrt3}{2}\,\delta
 \left(H(P)\log\frac1\delta+\frac{4\pi}{\mu\Vol(M)}\right)+O(\delta).
\end{equation}
At any interior critical point of $F_\mu$, the function $W+\phi$ is a
critical point of $J_\mu$.
\end{lemma}

\begin{proof}
For any fixed $A>0$ and $\norm{\phi}_\mu\le A\sqrt\delta$, it follows from
\eqref{eq:exist-zero-mean} and \eqref{eq:exist-mean} that
\[
 \norm{W+\phi-U}_6\le C_A\big(b+\sqrt{\delta/\mu}\big)=o(1).
\]
Since $\norm{U}_6$ is bounded, H\"older's inequality yields
\begin{align*}
 \norm{D(\nabla J_\mu)(W+\phi)-L}_{\rm op}
 &\le C\mu^{-1}\norm{(W+\phi)_+^4-U^4}_{3/2}\\
 &\le C_A\mu^{-1}\big(b+\sqrt{\delta/\mu}\big)=o(1).
\end{align*}
The operator norm is taken with respect to $\norm{\cdot}_\mu$.
By Lemmas~\ref{lem:exist-error} and~\ref{lem:exist-inverse}, the map
on $K^\perp$ given by
\[
 \phi\longmapsto
 \phi-(\Pi^\perp L|_{K^\perp})^{-1}
             \Pi^\perp\nabla J_\mu(W+\phi)
\]
has value of norm at most $C\sqrt\delta$ at zero and derivative of
norm $o(1)$ on the ball of radius $A\sqrt\delta$. Fix $A>2C$ and
then take $\mu$ sufficiently small. The map is a contraction of the
closed ball into itself, so its unique fixed point satisfies
\eqref{eq:exist-projection}.

For $\delta>0$ the functions $Z_j$ depend smoothly on $(\delta,P)$ in local coordinates.
Since their Gram matrix is invertible by \eqref{eq:exist-gram}, the
projections also depend smoothly on $(\delta,P)$. Locally, the restriction
of $\Pi^\perp$ to the orthogonal complement at a fixed nearby parameter
identifies that fixed space with $K_{\delta,P}^\perp$. In these coordinates
the derivative of the projected equation in $\phi$ is invertible by
Lemma~\ref{lem:exist-inverse} and the preceding operator estimate.
By H\"older's inequality, the map $v\mapsto(v_+)^5$ is of class $C^2$
from $L^6(M)$ to $L^{6/5}(M)$. The implicit function theorem gives the
claimed $C^2$ dependence, and uniqueness makes the local corrections agree.

By \eqref{eq:exist-weight} and the estimate for
$D(\nabla J_\mu)(W+\phi)-L$, the second derivative of $J_\mu$ is uniformly
bounded on the segment from $W$ to $W+\phi$. Hence
\[
 |F_\mu(\delta,P)-J_\mu(W)|
 \le \norm{\nabla J_\mu(W)}_\mu\norm{\phi}_\mu+C\norm{\phi}_\mu^2
 \le C\delta ,
\]
which proves \eqref{eq:exist-reduced}.

By \eqref{eq:exist-projection}, we write
$\nabla J_\mu(W+\phi)=\sum_{i=0}^2 c_i Z_i$.
At a critical point of $F_\mu$ we have
\[
 0=\delta\,\partial_{q_j}F_\mu
   =\sum_{i=0}^2 c_i (Z_i,\delta\,\partial_{q_j}(W+\phi))_\mu
 \qquad (j=0,1,2).
\]
Differentiating $(Z_i,\phi)_\mu=0$ gives
\begin{align*}
 (Z_i,\delta\,\partial_{q_j}(W+\phi))_\mu
 &=(Z_i,Z_j)_\mu+(Z_i,\delta\,\partial_{q_j}b)_\mu
       -(\delta\,\partial_{q_j}Z_i,\phi)_\mu\\
 &=(Z_i,Z_j)_\mu+o(1).
\end{align*}
Indeed, $\delta\,\partial_\delta b=b/2$, the tangential derivatives
of $b$ vanish, and $\norm{b}_\mu=O(\sqrt{\delta/\mu})$.
The last term is $O(\sqrt\delta)$ by \eqref{eq:exist-Z-norms} and
\eqref{eq:exist-projection}. Hence the coefficient matrix is invertible
by \eqref{eq:exist-gram}, and all $c_i$ vanish.
\end{proof}

We now use the expansion \eqref{eq:exist-reduced} to find an
interior maximum $(\delta_\mu,P_\mu)$ of $F_\mu$. By
Lemma~\ref{lem:exist-reduction}, this choice of scale and center
makes $W+\phi$ a critical point of $J_\mu$.

\begin{proof}[Proof of Lemma~\ref{lem:existence}]
Set $m=-\min_{\partial M}H>0$ and choose
$0<t_0<\frac{4\pi}{\Vol(M)m}$ in \eqref{eq:exist-range}.
To locate the maximum of the reduced energy, we write
\[
 s=\log\frac1\delta-\frac{4\pi}{\mu\Vol(M)m},\qquad
 \delta=\exp\!\left(-\frac{4\pi}{\mu\Vol(M)m}-s\right).
\]
Then \eqref{eq:exist-reduced} gives
\begin{equation}\label{eq:exist-max}
 \begin{aligned}
 &\frac{2}{\pi\sqrt3}\exp\!\left(\frac{4\pi}{\mu\Vol(M)m}\right)
 \left(F_\mu(\delta,P)-\frac{\sqrt3\,\pi^2}{8}\right)\\
 &\qquad =e^{-s}\left[ms-(H(P)+m)\log\frac1\delta+R_\mu(s,P)\right],
 \end{aligned}
\end{equation}
where $|R_\mu(s,P)|\le C$.
Choose $P_*\in\partial M$ with $H(P_*)=-m$ and fix $s_0>C/m$. Then
\[
 e^{-s_0}\bigl[ms_0+R_\mu(s_0,P_*)\bigr]\ge e^{-s_0}(ms_0-C)>0.
\]
For every $P\in\partial M$, we have $H(P)+m\ge0$. Thus
\[
 e^{-s}\left[ms-(H(P)+m)\log\frac1\delta+R_\mu(s,P)\right]
 \le e^{-s}(ms+C).
\]
Choose $L>s_0$ so large that
\[
 -mL+C<0,\qquad e^{-L}(mL+C)<e^{-s_0}(ms_0-C).
\]
Since $t_0<4\pi/(\Vol(M)m)$, all scales with $|s|\le L$ satisfy
\eqref{eq:exist-range} for sufficiently small $\mu$. The preceding
inequalities exclude $s=\pm L$ from the set of maxima.
The maximum on the compact set
$[-L,L]\times\partial M$ is attained at some $(s_\mu,P_\mu)$ with
$-L<s_\mu<L$. Thus $(\delta_\mu,P_\mu)$ is a critical point of $F_\mu$, where
\[
 \delta_\mu=\exp\!\left(-\frac{4\pi}{\mu\Vol(M)m}-s_\mu\right).
\]
Since $|s_\mu|<L$, we obtain
\[
 \log\frac1{\delta_\mu}=\frac{4\pi}{\mu\Vol(M)m}+O(1).
\]
Since $F_\mu(\delta_\mu,P_\mu)>\frac{\sqrt3\,\pi^2}{8}$,
\eqref{eq:exist-max} gives
\[
 0\le H(P_\mu)+m
 \le \frac{mL+C}{\log(1/\delta_\mu)}
 =O(\mu).
\]
Hence $H(P_\mu)\to\min_{\partial M}H$.

For $u_\mu=W+\phi$ at $(\delta_\mu,P_\mu)$, \eqref{eq:exist-W}
and \eqref{eq:exist-projection} give
\begin{equation}\label{eq:exist-closeness}
 \norm{u_\mu-U_{\delta_\mu,P_\mu}}_{H^1(M)}
 \le C\left(\frac{\sqrt{\delta_\mu}}{\mu}
                  +\sqrt{\frac{\delta_\mu}{\mu}}\right)\to0 .
\end{equation}
By Lemma~\ref{lem:exist-reduction}, $\nabla J_\mu(u_\mu)=0$, and
testing with the negative part of $u_\mu$ shows that $u_\mu$ is a
nonnegative weak solution of \eqref{eq:manifold}.
For sufficiently small $\mu>0$, $u_\mu$ is nonconstant since
\[
 J_\mu(u_\mu)=F_\mu(\delta_\mu,P_\mu)>\frac{\sqrt3\,\pi^2}{8}
 >J_\mu(\mu^{1/4})=\frac{\Vol(M)\mu^{3/2}}{3}>J_\mu(0).
\]
The regularity argument of Cherrier~\cite[Theorem~1]{Cherrier}
gives $u_\mu\in C^2(M)$. The strong maximum principle and Hopf's
lemma then give $u_\mu>0$ on $M$.
\end{proof}

\section{Nonexistence of nonconstant positive solutions}\label{sec:rigidity}

We now prove the nonexistence part of Theorem~\ref{thm:existence}.
The following lemma also covers the case of a closed manifold.

\begin{lemma}\label{lem:nonexistence}
If $(M,g)$ is a compact connected three-dimensional Riemannian manifold
with smooth mean-convex boundary (possibly empty), then there exists
$\mu_0=\mu_0(M,g)>0$ such that, for $0<\mu<\mu_0$, the problem
\[
 -\Delta_g u+\mu u=u^5\quad\text{in }M^\circ,\qquad
 \partial_\nu u=0\quad\text{on }\partial M,
\]
admits no nonconstant positive solution.
\end{lemma}

Throughout this section, boundary conditions are omitted and boundary
integrals are understood to be zero when $\partial M=\varnothing$.
For a symmetric covariant tensor $K$ of order two, write
$K^\circ=K-\frac13(\tr_gK)g$. Given a smooth real function $f$, set
\[
 \begin{gathered}
 T(f)=(\HS f-2\,df\otimes df)^\circ,\\
 D(f)=\int_M|\nabla f|^2\dv,\qquad
 E(f)=\int_M|T(f)|^2\dv .
 \end{gathered}
\]
For $\partial M\ne\varnothing$, write $\nabla_T f$ for the tangential
gradient of $f$ and let $S=\II-Hg_{\partial M}$.
Since $\tr_{g_{\partial M}}\II=2H$, the tangential trace of $S$
vanishes. We first estimate the boundary integral involving $S$.

\begin{lemma}\label{lem:flux}
For every $f\in C^\infty(M)$,
\begin{equation}\label{eq:flux}
 \left|\int_{\partial M} S(\nabla_T f,\nabla_T f)\ds\right|
 \le C D(f)+C\sqrt{D(f)E(f)} .
\end{equation}
\end{lemma}
\begin{proof}
We only consider the case of nonempty boundary. On $\partial M$, set $N=\nu$ and regard $S$ as a self-adjoint endomorphism with $SN=0$. Choose a fixed neighborhood $U$ of $\partial M$ in $M$ parametrized by inward normal geodesics. Extend $N$ and $S$ to $U$ by parallel transport along these geodesics, and multiply $S$ by a smooth cutoff supported in $U$ and equal to one near $\partial M$. Then on $U$
\[
 |N|=1,\qquad SN=0,\qquad \tr_g S=0.
\]
The fields $S,\nabla S,\nabla N$ are bounded there. Set $p=\nabla f$ and consider the vector field
\[
 X=\langle Sp,p\rangle N-\langle N,p\rangle Sp
\]
on $U$, extended by zero to the rest of $M$. At the boundary we have
\[
 \langle X,\nu\rangle=\langle Sp,p\rangle
        =S(\nabla_T f,\nabla_T f).
\]
Simple calculations show that
\begin{align*}
 \divg\big(\langle Sp,p\rangle N\big)
   &= (\divg N)\langle Sp,p\rangle+\langle(\nabla_N S)p,p\rangle
      +2K(N,Sp),\\
 \divg\big(\langle N,p\rangle Sp\big)
   &=\langle\nabla_{Sp}N,p\rangle+K(Sp,N)+\langle N,p\rangle\big((\divg S)(p)+S:K\big).
\end{align*}
Here $K=\HS f$, $(\divg S)(p)=\sum_i\langle(\nabla_{e_i}S)p,e_i\rangle$ in an orthonormal frame and $S:K$ denotes full contraction. Thus
\[
 \divg X=K(N,Sp)-\langle N,p\rangle S:K+\mathcal R,
 \qquad |\mathcal R|\le C|p|^2.
\]
By the decomposition
\[
 K=T(f)+2\,df\otimes df+
          \tfrac13(\Delta_g f-2|p|^2)g,
\]
we deduce
we obtain
\[
 \divg X=T(f)(N,Sp)-\langle N,p\rangle S:T(f)+\mathcal R.
\]
Since $|N|=1$ on $U$ and $S$ is bounded, the divergence theorem gives
\begin{align*}
 \left|\int_{\partial M}S(\nabla_T f,\nabla_T f)\ds\right|
 &\le\int_M|\divg X|\dv\\
 &\le C\int_M\big(|T(f)|\,|p|+|p|^2\big)\dv .
\end{align*}
The Cauchy--Schwarz inequality now gives \eqref{eq:flux}.
\end{proof}

Let $u$ be a positive solution of the problem in Lemma~\ref{lem:nonexistence}. The strong maximum principle and the boundary point lemma give positivity up to the boundary. Put $f=\log u$, $p=\nabla f$, $q=|p|^2$ and $K=\HS f$. Then $f$ satisfies
\begin{equation}\label{eq:log}
 \Delta_g f=\mu-u^4-q,\qquad
 D(f)+\int_M u^4\dv=\mu\Vol(M).
\end{equation}
We now present an identity satisfied by \(f\).

\begin{lemma}\label{lem:longtensor}
With the above notation, we have
\begin{equation}\label{eq:identity}
 E(f)+\int_{\partial M}\II(p,p)\ds+\int_M\Ric(p,p)\dv
       =\tfrac83\mu D(f).
\end{equation}
\end{lemma}
\begin{proof}
The covariant derivative commutation formula and the product rule give
\[
 \divg T(f)=\Ric(p,\cdot)+\tfrac23d\Delta_g f
                  -2(\Delta_g f)\,df-\tfrac23 K(p,\cdot).
\]
Differentiating \eqref{eq:log} and using
$K(p,\cdot)=T(f)(p,\cdot)+\tfrac13(\Delta_g f+4q)\,df$ yield
\[
 \divg T(f)=\Ric(p,\cdot)-2T(f)(p,\cdot)-\tfrac83\mu\,df .
\]
Since $T(f)$ is trace-free, we have
\[
 T(f):K=|T(f)|^2+2T(f)(p,p).
\]
Thus
\[
 \divg(T(f)p)=(\divg T(f))(p)+T(f):K
   =|T(f)|^2+\Ric(p,p)-\tfrac83\mu q ,
\]
where $T(f)p$ is the metric dual of $T(f)(p,\cdot)$.

On $\partial M$, the Neumann condition gives $\langle p,\nu\rangle=0$.
Differentiating this identity along the tangential vector $p$ gives
\[
 \langle T(f)p,\nu\rangle=K(p,\nu)
   =-\langle p,\nabla_p\nu\rangle=-\II(p,p).
\]
The divergence theorem now gives \eqref{eq:identity}.
\end{proof}

Assume $H\ge0$ and $0<\mu\le1$. On the boundary $\II(p,p)=H|p|^2+S(p,p)$. Since the Ricci tensor on $M$ has a lower bound, Lemmas~\ref{lem:flux} and~\ref{lem:longtensor} imply
\[
 E(f)+\int_{\partial M}H|p|^2\ds
 \le C D(f)+C\sqrt{E(f)D(f)}.
\]
By Young's inequality,
\[
 C\sqrt{E(f)D(f)}\le\tfrac12 E(f)+\tfrac{C^2}{2}D(f).
\]
Combining these inequalities with \eqref{eq:log}, we obtain
\begin{equation}\label{eq:small}
 \tfrac12 E(f)+\int_{\partial M}H|p|^2\ds\le C D(f),
 \qquad E(f)+D(f)\le C\mu .
\end{equation}

The following lemma provides the estimate for a general Neumann function.
\begin{lemma}\label{lem:longhess}
Let $v$ be smooth with $\partial_\nu v=0$, and put $\bar v=\Vol(M)^{-1}\int_M v\dv$. Then
\begin{equation}\label{eq:hess}
 \norm{v-\bar v}_{H^2(M)}\le
 C\big(\norm{(\HS v)^\circ}_{L^2(M)}+\norm{\nabla v}_{L^2(M)}\big).
\end{equation}
\end{lemma}
\begin{proof}
The product rule and the commutation formula for the Hessian give
\begin{align*}
 \divg\big((\Delta_g v)\nabla v\big)
 &=\langle\nabla\Delta_g v,\nabla v\rangle+(\Delta_g v)^2,\\
 \divg\big((\HS v)\nabla v\big)
 &=\langle\nabla\Delta_g v,\nabla v\rangle
   +\Ric(\nabla v,\nabla v)+|\HS v|^2 .
\end{align*}
Subtracting the second identity from the first, we find
\[
 \divg\big((\Delta_g v)\nabla v-(\HS v)\nabla v\big)
 =(\Delta_g v)^2-|\HS v|^2-\Ric(\nabla v,\nabla v).
\]
On $\partial M$ the first vector field is tangential and
$(\HS v)(\nabla v,\nu)=-\II(\nabla v,\nabla v)$. The divergence theorem then gives the Neumann case of Reilly's identity \cite{Reilly},
\[
 \int_M(\Delta_g v)^2\dv=\int_M|\HS v|^2\dv
        +\int_M\Ric(\nabla v,\nabla v)\dv
        +\int_{\partial M}\II(\nabla v,\nabla v)\ds .
\]
Combining this identity with
$|(\HS v)^\circ|^2=|\HS v|^2-(\Delta_g v)^2/3$ yields
\[
 \|\HS v\|_2^2=\tfrac32\|(\HS v)^\circ\|_2^2
     +\tfrac12\int_M\Ric(\nabla v,\nabla v)\dv
     +\tfrac12\int_{\partial M}\II(\nabla v,\nabla v)\ds .
\]

To estimate the boundary term, extend $\nu$ to a smooth vector field
$Y$ on $M$ supported near $\partial M$, taking $Y=0$ if the boundary
is empty. The divergence theorem gives
\begin{align*}
 \int_{\partial M}|\nabla v|^2\ds
 &=\int_M\big((\divg Y)|\nabla v|^2+2(\HS v)(Y,\nabla v)\big)\dv\\
 &\le C\|\nabla v\|_2^2+C\|\HS v\|_2\|\nabla v\|_2 .
\end{align*}
Since the Ricci tensor and $\II$ are bounded, the preceding boundary estimate and Young's inequality give
\begin{align*}
 \|\HS v\|_2^2
 &\le \tfrac32\|(\HS v)^\circ\|_2^2
       +C\|\nabla v\|_2^2+C\int_{\partial M}|\nabla v|^2\ds\\
 &\le \tfrac32\|(\HS v)^\circ\|_2^2
       +\tfrac12\|\HS v\|_2^2+C\|\nabla v\|_2^2 .
\end{align*}
Subtracting $\tfrac12\|\HS v\|_2^2$ from both sides and applying Poincar\'e's inequality to $v-\bar v$, we obtain
\begin{align*}
 \|v-\bar v\|_{H^2(M)}
 &\le C\big(\|v-\bar v\|_2+\|\nabla v\|_2+\|\HS v\|_2\big)\\
 &\le C\big(\|(\HS v)^\circ\|_2+\|\nabla v\|_2\big).
\end{align*}
This completes the proof.
\end{proof}

\begin{proof}[Proof of Lemma~\ref{lem:nonexistence}]
To apply Lemma~\ref{lem:longhess} we choose a function whose trace-free Hessian contains exactly $T(f)$. Set
\[
 v=\frac{e^{-2f}}{\|e^{-2f}\|_\infty}
    =\left(\frac{\min_M u}{u}\right)^2 .
\]
It satisfies $\partial_\nu v=0$, $0<v\le1$ and $\max_M v=1$. Direct differentiation gives
\begin{equation}\label{eq:v}
 \nabla v=-2v\nabla f,\qquad
 (\HS v)^\circ=-2vT(f).
\end{equation}
By \eqref{eq:small}, \eqref{eq:hess} and \eqref{eq:v},
\[
 \|v-\bar v\|_{H^2(M)}
 \le 2C\big(\sqrt{D(f)}+\sqrt{E(f)}\big)
 \le C\sqrt{\mu}.
\]
Since $H^2(M)$ embeds continuously into $C^0(M)$ in dimension three,
\[
 1-\left(\frac{\min_M u}{\max_M u}\right)^2=1-\min_M v
   \le 2\|v-\bar v\|_\infty\le C\sqrt{\mu}.
\]
Integrating $-\Delta_g u+\mu u=u^5$ over $M$ gives
\[
  (\min_M u)^4\le \frac{\int_M u^5\dv}{\int_M u\dv}=\mu\le(\max_M u)^4.
\]
Choose $\mu_1>0$ so that $C\sqrt{\mu}\le\tfrac12$ for $0<\mu<\mu_1$. Combining the two inequalities gives
\begin{equation}\label{eq:profile-uniform}
 (1-C\sqrt{\mu})^{1/2}\mu^{1/4}
 \le \min_M u\le\mu^{1/4}\le\max_M u
 \le (1-C\sqrt{\mu})^{-1/2}\mu^{1/4}.
\end{equation}
In particular, concentration of critical mass at small $\mu$ has already been excluded. More explicitly, integration of \eqref{eq:profile-uniform} gives
\[
 (1-C\sqrt{\mu})^3 \le
 \frac{\int_M u^6\dv}{\mu^{3/2}\Vol(M)}
 \le (1-C\sqrt{\mu})^{-3}.
\]
By \eqref{eq:profile-uniform}, we get $(\max_M u)^4\le4\mu$ for $0<\mu<\mu_1$.

Let $\lambda_1>0$ be the first positive Neumann eigenvalue of $-\Delta_g$ and define
\[
 \bar u=\frac{1}{\Vol(M)}\int_M u\dv.
\]
Testing $-\Delta_g u+\mu u=u^5$ with $u-\bar u$ and using $\partial_\nu u=0$, we obtain
\[
 \int_M|\nabla u|^2\dv+\mu\int_M(u-\bar u)^2\dv
   =\int_M(u^5-\bar u^5)(u-\bar u)\dv .
\]
Since $\min_M u\le u(x)\le\max_M u$ for every $x\in M$ and
$\min_M u\le\bar u\le\max_M u$, the mean value theorem gives
\[
 (u^5-\bar u^5)(u-\bar u)\le5(\max_M u)^4(u-\bar u)^2.
\]
Using the spectral gap, we obtain
\[
 (\lambda_1+\mu)\|u-\bar u\|_2^2
 \le 5(\max_M u)^4\|u-\bar u\|_2^2
 \le 20\mu\|u-\bar u\|_2^2 .
\]
Take $\mu_0=\min\{1,\mu_1,\lambda_1/19\}$. For $0<\mu<\mu_0$ we obtain $u=\bar u$ on $M$. Substitution in the equation gives $u=\mu^{1/4}$.
\end{proof}

\begin{proof}[Proof of Theorem~\ref{thm:existence}]
If $\min_{\partial M}H<0$, Lemma~\ref{lem:existence} gives a
nonconstant positive solution of \eqref{eq:manifold} satisfying
\eqref{eq:exist-profile} and \eqref{eq:exist-delta}. If $H\ge0$
on $\partial M$, Lemma~\ref{lem:nonexistence} shows that
\eqref{eq:manifold} admits no nonconstant positive solution for
all sufficiently small $\mu>0$.
\end{proof}

\begin{proof}[Proof of Theorem~\ref{thm:euclidean}]
The result follows by applying Theorem~\ref{thm:existence} to
$M=\overline\Omega\subset\R^3$ with the induced metric.
\end{proof}

\section*{Acknowledgement}
The research was supported by NSFC-11901582.
We used AI assistance in developing and checking some of the mathematical arguments.

\end{document}